\documentclass[11pt,reqno]{amsart}
\usepackage[letterpaper, total={6in, 8in}, left=1.25in, top=1.5in]{geometry}

\usepackage{amsmath}
\usepackage{amsfonts}
\usepackage{amssymb}
\usepackage{graphicx}
\usepackage{color}
\usepackage{hyperref}
\numberwithin{equation}{section}
\newtheorem{theorem}{Theorem}[section]
\newtheorem{proposition}[theorem]{Proposition}
\newtheorem{lemma}[theorem]{Lemma}

\theoremstyle{remark}
\newtheorem{remark}[theorem]{Remark}

\newcommand{\R}{\mathbb R}
\newcommand{\ov}{\overline}

\newcommand{\p}{\partial}

\newcommand{\ds}{\,d\sigma}
\begin{document}
\title[A PPW inequality for Robin eigenvalues]{A Payne--P\'olya--Weinberger inequality for the Robin Laplacian with prescribed first eigenvalue}

\author{Weixuan Tang}
\address{Weixuan Tang, School of Mathematical Sciences, Fudan University,
200433, Shanghai, China}
\email{24110180046@m.fudan.edu.cn}

\author{Kui Wang} 
\address{School of Mathematical Sciences, Soochow University, Suzhou, 215006, China}
\email{kuiwang@suda.edu.cn}

\author{Anqiang Zhu}
\address{School of Mathematics and Statistics, Wuhan University, Wuhan 430072, China}
\thanks{Corresponding author. Email: \href{mailto:aqzhu.math@whu.edu.cn}{aqzhu.math@whu.edu.cn} (A. Zhu).}
\email{aqzhu.math@whu.edu.cn}


\begin{abstract}
Let $\Omega$ be a bounded connected Lipschitz domain in $\R^n$, $n\geq2$, and let $\beta>0$. Let $B_R$ be a ball such that $\lambda_1^\beta(B_R)=\lambda_1^\beta(\Omega)$. We prove that $\lambda_2^\beta(\Omega)\leq\lambda_2^\beta(B_R)$, with equality if and only if $\Omega$ is a translate of $B_R$. The proof is based on a weighted integral comparison for the rearrangement of the first Robin eigenfunction.
\end{abstract}
\maketitle

\section{Introduction}
Let $\lambda_i^D(\Omega)$ denote the $i$th Dirichlet eigenvalue of the Laplacian on a bounded domain $\Omega$ in $\R^n$. Payne, P\'olya and Weinberger \cite{PPW} proved that $\lambda_2^D(\Omega)/\lambda_1^D(\Omega)\leq3$ for bounded planar domains and conjectured that the best upper bound is attained by the disk. Ashbaugh and Benguria \cite{AB92,AB} proved the conjecture in all dimensions. More precisely, if $B$ is a ball in $\R^n$, then
\begin{align*}
 \frac{\lambda_2^D(\Omega)}{\lambda_1^D(\Omega)}
 \leq\frac{\lambda_2^D(B)}{\lambda_1^D(B)}
 =\frac{j_{n/2,1}^2}{j_{n/2-1,1}^2},
\end{align*}
where $j_{\nu,1}$ denotes the first positive zero of the Bessel function $J_\nu$.

Since the ratio on the right-hand side is independent of the radius of $B$, the Payne--P\'olya--Weinberger inequality can also be written as
\begin{align*}
 \lambda_2^D(\Omega)\leq\lambda_2^D(B)
 \quad\text{if}\quad \lambda_1^D(\Omega)=\lambda_1^D(B).
\end{align*}
These two formulations lead to different comparison problems on spaces of constant curvature. For domains contained in a hemisphere of $\mathbb S^n$, Ashbaugh and Benguria \cite{ABS} obtained an upper bound for the ratio in terms of a geodesic ball of the same volume. In hyperbolic space $\mathbb H^n$, Benguria and Linde \cite{BLH} proved that a geodesic ball maximizes the second Dirichlet eigenvalue among domains with the same first Dirichlet eigenvalue.

In this paper, we consider the Robin eigenvalue problem
\begin{align*}
 \begin{cases}
 -\Delta u=\lambda u,&\quad\text{in }\Omega,\\
 \dfrac{\p u}{\p\nu}+\beta u=0,&\quad\text{on }\p\Omega,
 \end{cases}
\end{align*}
where $\Omega$ is a bounded connected Lipschitz domain in $\R^n$, $n\geq2$, $\nu$ is the unit outer normal to $\p\Omega$ and $\beta$ is a positive constant. We denote the eigenvalues, repeated according to their multiplicities, by
\begin{align*}
 0<\lambda_1^\beta(\Omega)<\lambda_2^\beta(\Omega)
 \leq\lambda_3^\beta(\Omega)\leq\cdots\to\infty.
\end{align*}
Throughout the paper, the Robin boundary condition is understood in the weak sense. In particular, an eigenfunction $u$ satisfies
\begin{equation}\label{weak}
 \int_\Omega\langle\nabla u,\nabla\varphi\rangle\,dx
 +\beta\int_{\p\Omega}u\varphi\ds
 =\lambda\int_\Omega u\varphi\,dx,\qquad \varphi\in H^1(\Omega).
\end{equation}
By the variational characterization of the Robin eigenvalues, we have, for any $t>0$,
\begin{equation}\label{scale}
 \lambda_i^\beta(t\Omega)=t^{-2}\lambda_i^{t\beta}(\Omega).
\end{equation}
Let $B_R$ be the ball of radius $R$ centered at the origin. By \eqref{scale},
\begin{align*}
 \frac{\lambda_2^\beta(B_R)}{\lambda_1^\beta(B_R)}=Q(\beta R),
 \qquad Q(t)=\frac{\lambda_2^t(B_1)}{\lambda_1^t(B_1)},\quad t>0.
\end{align*}
Dai and Sun \cite[Theorem~1.3]{DS} proved that $Q$ is strictly decreasing. Hence the ratio decreases strictly with $R$ for fixed $\beta>0$.

For $\beta>0$, the ball minimizes the first Robin eigenvalue among domains of given volume. Bossel \cite{Bossel} proved this result for smooth planar domains and Daners \cite{Daners} extended it to Lipschitz domains in arbitrary dimensions. Chen, Wang and Zhu \cite{CWZ} obtained Faber--Krahn type inequalities for the first Robin eigenvalue of the weighted Laplacian in Euclidean and hyperbolic spaces. On Riemannian manifolds, Li and Wang proved comparison theorems for the first Robin eigenvalue of the $p$-Laplacian \cite{LW} and for the Robin heat kernel \cite{LWH}.

For the second Robin eigenvalue, Freitas and Laugesen \cite{FL} proved that the ball is a maximizer among Euclidean domains of given volume for a range of negative Robin parameters. Li, Wang and Wu \cite{LWW} obtained the corresponding result in hyperbolic space for $-\sigma_1(B)\leq\beta\leq0$, where $\sigma_1(B)$ denotes the first nonzero Steklov eigenvalue of the comparison ball. For the weighted Laplacian with measure $e^{h(|x|)}\,dx$, where $h\in C^2([0,\infty))$ is nondecreasing and convex, Gao, Wang and Zhu \cite{GWZ} proved an analogous result for domains symmetric about the origin and of prescribed weighted volume.

Payne and Schaefer \cite{PS01} (see also \cite[Section~1]{DS}) asked whether the disk maximizes the ratio $\lambda_2^\beta/\lambda_1^\beta$ among planar domains of given area for all $\beta>0$ or for some range of positive $\beta$. For $\beta>0$, Laugesen's Conjecture~G \cite{L19} in the convex case asserts that every bounded convex domain $\Omega\subset\R^n$ satisfies
\begin{equation}\label{volume}
 \frac{\lambda_2^\beta(\Omega)}{\lambda_1^\beta(\Omega)}
 \leq\frac{\lambda_2^\beta(B_\rho)}{\lambda_1^\beta(B_\rho)},
 \qquad |B_\rho|=|\Omega|.
\end{equation}
Without convexity, the inequality fails in general. Indeed, for each $\beta>0$, Dai and Sun \cite[Theorem~1.4]{DS} constructed smooth connected domains of prescribed volume for which the ratio in \eqref{volume} is arbitrarily large. In the plane, these domains can even be chosen to be simply connected. It was proved in \cite{GWZ2} that there exists a universal constant $\beta_*>0$ such that \eqref{volume} holds for every bounded convex planar domain of area $\pi\rho^2$ whenever $\beta\rho\geq\beta_*$, with equality if and only if the domain is a disk.

We recall a sufficient condition for \eqref{volume}. For simplicity, assume that $\Omega$ is a bounded connected $C^2$ domain with $|\Omega|=|B_1|$. Let $u$ be a positive first Robin eigenfunction on $\Omega$ and set
\begin{align*}
 m_\p=\max_{\p\Omega}u,\qquad
 \widetilde{R}=\left(\frac{|\{x\in\Omega:u(x)>m_\p\}|}{|B_1|}\right)^{1/n},
 \qquad r_1=\left(\frac{\lambda_1^\beta(B_1)}{\lambda_1^\beta(\Omega)}\right)^{1/2}.
\end{align*}
By boundary regularity and Hopf's lemma, $u\in C^1(\ov\Omega)$ and $u>0$ on $\ov\Omega$. Since $\p_\nu u=-\beta u<0$ on $\p\Omega$, we have $m_\p<\max_{\ov\Omega}u$ and hence $\widetilde R>0$. For $t>m_\p$, the set $\{u>t\}$ is compactly contained in $\Omega$, so integration over this set produces no boundary term on $\p\Omega$. Dai and Shi \cite[Corollary~1.3]{DShi} obtained \eqref{volume} under the assumption $\widetilde{R}\geq r_1$. Dai and Sun \cite[Theorems~1.1 and~1.2]{DS} characterized the equality case and obtained an upper bound depending on $\widetilde{R}$ when $\widetilde{R}<r_1$ by varying the Robin parameter on the ball. By \eqref{scale}, the radius $r_1$ satisfies
\begin{align*}
 \lambda_1^{\beta/r_1}(B_{r_1})=\lambda_1^\beta(\Omega).
\end{align*}
It is natural to ask whether the ball maximizes the second Robin eigenvalue when both the first eigenvalue and the Robin parameter are prescribed. We answer this question in the affirmative.

\begin{theorem}\label{main}
Let $\Omega\subset\R^n$, $n\geq2$, be a bounded connected Lipschitz domain and let $\beta>0$. If $B_R$ is a ball satisfying
\begin{align*}
 \lambda_1^\beta(\Omega)=\lambda_1^\beta(B_R),
\end{align*}
then
\begin{equation}\label{ppw}
 \lambda_2^\beta(\Omega)\leq\lambda_2^\beta(B_R).
\end{equation}
Equality holds if and only if $\Omega$ is a translate of $B_R$.
\end{theorem}

The radius $R$ in Theorem~\ref{main} is uniquely determined. Indeed, by the variational characterization of the first eigenvalue,
\begin{align*}
 \lambda_1^\beta(B_R)=
 \min_{\substack{v\in H^1(B_1)\\ \int_{B_1}v^2\,dx=1}}
 \left\{\frac1{R^2}\int_{B_1}|\nabla v|^2\,dx+
 \frac{\beta}{R}\int_{\p B_1}v^2\ds\right\}.
\end{align*}
Comparing the two terms in the above variational formula for $0<R<S$, we obtain
\begin{align*}
 \left(\frac RS\right)^2\lambda_1^\beta(B_R)
 \leq\lambda_1^\beta(B_S)
 \leq\frac RS\lambda_1^\beta(B_R).
\end{align*}
Thus $R\mapsto\lambda_1^\beta(B_R)$ is continuous and strictly decreasing from $+\infty$ to zero.

The novelty of Theorem~\ref{main} is that the sharp upper bound for $\lambda_2^\beta(\Omega)$ depends only on $n$, $\beta$ and $\lambda_1^\beta(\Omega)$. No convexity assumption on $\Omega$ or condition on the level sets of the first eigenfunction is needed.

We now compare \eqref{ppw} with \eqref{volume}. Let $|B_\rho|=|\Omega|$. By the Robin Faber--Krahn inequality, $\lambda_1^\beta(B_R)=\lambda_1^\beta(\Omega)\geq\lambda_1^\beta(B_\rho)$, so $R\leq\rho$. By the monotonicity of $Q$,
\begin{align*}
 \frac{\lambda_2^\beta(B_\rho)}{\lambda_1^\beta(B_\rho)}
 =Q(\beta\rho)\leq Q(\beta R)
 =\frac{\lambda_2^\beta(B_R)}{\lambda_1^\beta(B_R)}.
\end{align*}
Thus \eqref{volume}, whenever valid, implies \eqref{ppw}.
We next compare our bound with that of Dai and Sun \cite[Theorem~1.2]{DS}. Assume again that $\Omega$ is of class $C^2$ and $|\Omega|=|B_1|$. Write $\Lambda=\lambda_1^\beta(\Omega)$. The two upper bounds for $\lambda_2^\beta(\Omega)/\Lambda$ are $Q(\beta R)$ and $Q(\widehat{\beta})$, respectively, where $\widehat\beta\in(0,\infty]$ and
\begin{align*}
 \lambda_1^{\beta R}(B_1)=\Lambda R^2,\qquad
 \lambda_1^{\widehat\beta}(B_1)=\min\{\Lambda\widetilde R^2,\lambda_1^D(B_1)\}.
\end{align*}
Here $\lambda_1^\infty(B_1)=\lambda_1^D(B_1)$ and $Q(\infty)=\lim_{t\to\infty}Q(t)$. Since $\lambda_1^t(B_1)$ is strictly increasing in $t$ and $Q$ is strictly decreasing, our bound is sharper for $\widetilde R<R$ and that of Dai and Sun is sharper for $\widetilde R>R$. The two bounds agree when $\widetilde R=R$.

In the proof of Theorem~\ref{main}, we follow Ashbaugh and Benguria \cite{AB} and construct test functions using the quotient of the radial parts of the first two eigenfunctions on the ball. By the Hardy--Littlewood inequality, it suffices to prove the integral comparison \eqref{weight} for the rearrangement of the first eigenfunction $u$ on $\Omega$.
The main difficulty arises when the closure of a superlevel set of $u$ meets $\p\Omega$. Let $\Gamma_t=\{x\in\p\Omega:u(x)>t\}$. For almost every $t$, we have
\begin{align*}
 \int_{\Gamma_t}u\ds=T(t)-tT'(t),\qquad T(t)=\int_{\p\Omega}(u-t)_+\ds.
\end{align*}
We include $T$ in the definition of $c$ in \eqref{defc}. The term involving $T'$ then appears upon differentiation. On the ball, $c$ coincides with $-z'/z$, where $z$ is a positive first eigenfunction. For a general domain, we show that $c\leq -z'/z$ up to the radius of the comparison ball. The key point is to continue the integral comparison beyond this radius until $c$ first reaches $\beta$.

This paper is organized as follows. Sections~\ref{ball} and~\ref{inner} deal with the first two Robin eigenfunctions on the ball. In Section~\ref{rearr}, we study the rearrangement of $u$. We prove Theorem~\ref{main} in Section~\ref{proofmain}.

\section{The first two Robin eigenfunctions on the ball}\label{ball}
By \eqref{scale}, replacing $\Omega$ by $R^{-1}\Omega$ and $\beta$ by $\beta R$, we may assume that $R=1$ and $\lambda_1^\beta(\Omega)=\lambda_1^\beta(B_1)$. Write $B=B_1$, $\omega_n=|B|$ and
\begin{align*}
 d=n-1,\quad P(r)=n\omega_n r^d,\quad
 \lambda=\lambda_1^\beta(B),\quad\mu=\lambda_2^\beta(B),\quad\delta=\mu-\lambda.
\end{align*}
Let $z$ be a positive first eigenfunction on $B$. By simplicity and rotational invariance, $z$ is radial. The second eigenspace is spanned by $v(r)x_i/r$, $1\leq i\leq n$, where $v>0$ on $(0,1]$ and $v(0)=0$ (see \cite[Proposition A.1]{DS}). The functions $z$ and $v$ satisfy
\begin{align*}
 z''+\frac dr z'+\lambda z=0, \quad z'(0)=0,\quad z'(1)+\beta z(1)=0,
\end{align*}
and
\begin{align*}
 v''+\frac dr v'+\left(\mu-\frac d{r^2}\right)v=0,\quad v(0)=0,\quad v'(1)+\beta v(1)=0.
\end{align*}
We normalize $v$ by $v(1)=z(1)$ and set, for $0<r\leq1$,
\begin{align*}
 g=\frac vz,\qquad a=-\frac{z'}z,\qquad q=\frac{rg'}g,\qquad w=gg'.
\end{align*}
We define $g(0)=a(0)=w(0)=0$ and $q(0)=1$ by continuity. Indeed, near zero we have $z(r)=z(0)+O(r^2)$ and $v(r)=v'(0)r+O(r^3)$ with $v'(0)>0$. The Robin boundary conditions give $a(1)=\beta$ and $g'(1)=0$. Since $g(1)=1$, we extend $g$ to a $C^1$ function by setting $g(r)=1$ for $r>1$.

Differentiating $a=-z'/z$ and using $z^2g'=zv'-vz'$ in the radial equations, we obtain, for $0<r<1$,
\begin{align}\label{ode}
 a'=\lambda+a^2-\frac dr a,\qquad
 (Pz^2g')'=Pz^2\left(\frac d{r^2}-\delta\right)g.
\end{align}
The function $Pz^2g'$ vanishes at both endpoints. Integrating the second equation in \eqref{ode}, we have
\begin{align*}
 (\delta-d)\int_0^1 Pz^2g\,dr
 =d\int_0^1 (r^{-2}-1)Pz^2g\,dr>0.
\end{align*}
In particular, $\delta>d$. Set
\begin{align*}
 \tau=\frac{\lambda}{\beta},\quad \ell=\tau+\beta-d,\quad
 L=a'(1)=\beta\ell,\quad k=\delta-d.
\end{align*}

\begin{lemma}\label{radial}
The function $a$ is strictly increasing on $[0,1]$ and $\ell>1$. The function $q$ is strictly decreasing and strictly concave on $[0,1]$, with $q(0)=1$ and $q(1)=0$. In particular, $g'>0$ on $(0,1)$. Moreover,
\begin{align*}
 W(r)=g'(r)^2+\left(\frac d{r^2}-\delta\right)g(r)^2
\end{align*}
is bounded and strictly decreasing on $(0,\infty)$.
\end{lemma}
\begin{proof}
For $m\geq2$ and $\nu=m/2-1$, let $j_{\nu,i}$ denote the $i$th positive zero of $J_\nu$. The Mittag--Leffler expansion of $J_{\nu+1}(t)/J_\nu(t)$ (see Watson \cite[Section~15.41, p.~498]{Watson}), multiplied by $t$ and evaluated at $t=\sqrt x$, gives
\begin{align*}
 F_m(x)=\frac{\sqrt x J_{\nu+1}(\sqrt x)}{J_\nu(\sqrt x)}
 =\sum_{i=1}^\infty\frac{2x}{j_{\nu,i}^2-x},\qquad 0\leq x<j_{\nu,1}^2.
\end{align*}
The value at zero is understood by continuity. The series and its derivatives converge locally uniformly below the first pole. In particular, all derivatives of positive order are positive there for $x\geq0$. Using the recurrence relation $tJ_\nu(t)=2(\nu+1)J_{\nu+1}(t)-tJ_{\nu+2}(t)$ \cite[p.~45]{Watson} and the Bessel equation, respectively, we obtain
\begin{equation}\label{F}
 F_m(x)=\frac{x}{m-F_{m+2}(x)},\qquad
 2xF_m'(x)=x+F_m(x)^2-(m-2)F_m(x).
\end{equation}
The first identity in \eqref{F} gives $F_m'(0)=1/m$. Both quotients are defined on the indicated interval since the first positive zero of $J_\nu$ is strictly increasing in $\nu$ for $\nu\geq0$ \cite[Section~15.6, p.~508]{Watson}.

Taking $\nu=n/2-1$, we may write the regular solutions as
\begin{align*}
 z(r)=c_zr^{-\nu}J_\nu(\sqrt\lambda\,r),\qquad
 v(r)=c_vr^{-\nu}J_{\nu+1}(\sqrt\mu\,r),
\end{align*}
where $c_z,c_v>0$. Since $z,v>0$ on $(0,1]$, we have $\lambda<j_{\nu,1}^2$ and $\mu<j_{\nu+1,1}^2$. Taking logarithmic derivatives gives $rz'/z=-F_n(\lambda r^2)$ and $rv'/v=1-F_{n+2}(\mu r^2)$. Thus, by the Robin boundary conditions and the definition of $q$,
\begin{align*}
 F_n(\lambda)=\beta,\quad F_{n+2}(\mu)=\beta+1,\quad
 ra=F_n(\lambda r^2),\quad q=1+F_n(\lambda r^2)-F_{n+2}(\mu r^2).
\end{align*}
By the expansion of $F_n$, the power series for $a$ contains only odd powers of $r$, all with positive coefficients. Thus $a'>0$ and $\beta\ell=a'(1)>a(1)=\beta$, which gives $\ell>1$.

We claim that
\begin{align*}
 \frac{j_{\nu+1,i}}{\sqrt\mu}<\frac{j_{\nu,i}}{\sqrt\lambda},
 \qquad i\geq1.
\end{align*}
We continue the two Bessel solutions to $r\geq1$ and denote them by $\widehat z$ and $\widehat v$. We keep $g=1$ for $r\geq1$. Set $t_i=j_{\nu,i}/\sqrt\lambda$ and $\mathcal W=P(\widehat z\widehat v'-\widehat v\widehat z')$. By the radial equations and the Robin boundary conditions,
\begin{align*}
 \mathcal W'=\left(\frac d{r^2}-\delta\right)P\widehat z\widehat v,
 \qquad \mathcal W(1)=0.
\end{align*}
Since $\delta>d$, the coefficient $d/r^2-\delta$ is negative for $r\geq1$. If $\widehat v$ has no zero in $(1,t_1)$, then $\mathcal W'<0$ there, whereas $\mathcal W(t_1)\geq0$ since $\widehat z'(t_1)<0$. Similarly, if $\widehat v$ has no zero in $(t_i,t_{i+1})$, we may choose the signs of the two solutions so that both are positive on this interval. Then $\mathcal W(t_i)\leq0$ and $\mathcal W(t_{i+1})\geq0$, again contradicting $\mathcal W'<0$. Thus $\widehat v$ has at least one zero in $(1,t_1)$ and in each $(t_i,t_{i+1})$, proving the claim.

It follows that $\mu/j_{\nu+1,i}^2>\lambda/j_{\nu,i}^2$. Expanding both Bessel quotients in powers of $r$, we obtain, for $0\leq r\leq1$,
\begin{equation}\label{qseries}
 q(r)=1-\sum_{j\geq1}c_jr^{2j},\qquad c_j>0,\qquad\sum_{j\geq1}c_j=1.
\end{equation}
Indeed, the coefficients are
\begin{align*}
 c_j=2\sum_{i\geq1}\left[
 \left(\frac{\mu}{j_{\nu+1,i}^2}\right)^j-
 \left(\frac{\lambda}{j_{\nu,i}^2}\right)^j\right].
\end{align*}
Their sum is one since $q(1)=0$. The series in \eqref{qseries} has radius of convergence greater than one, as both $\lambda$ and $\mu$ lie strictly below the respective first poles. Differentiating term by term gives $q'<0$ and $q''<0$ on $(0,1)$. In particular, $q>0$ and hence $g'>0$ there. Since $(g/r)'=(q-1)g/r^2<0$, it follows that
\begin{align*}
 W=(g/r)^2(q^2+d)-\delta g^2
\end{align*}
is strictly decreasing on $(0,1)$. Since $g(r)=O(r)$ at zero, $W$ is bounded near zero. The conclusion follows from the continuity of $W$ at $1$ and the identity $W=d/r^2-\delta$ for $r\geq1$.
\end{proof}

Multiplying the second equation in \eqref{ode} by $g$ and using the product rule, we obtain
\begin{equation}\label{ballid}
 (Pz^2w)'=Pz^2 W.
\end{equation}
In particular, $\int_0^1 Wz^2P\,dr=0$ since $w(0)=w(1)=0$. In Section~\ref{proofmain} we shall compare this integral with the corresponding integral for the rearrangement of the first eigenfunction on $\Omega$.

For this purpose we introduce a function $A$ on $[0,\infty)$. Let
\begin{align*}
 C=\frac{k}{L},\qquad L_r=\lambda+\beta^2-\frac{d\beta}r\quad(r\geq1),
\end{align*}
and set
\begin{align*}
 A(r)=\begin{cases}
 C+1-g(r)^2,&0\leq r\leq1,\\[2pt]
 \displaystyle\frac{\delta-d/r^2}{L_r},&r>1.
 \end{cases}
\end{align*}
We have $L_r\geq L_1=L>0$ for $r\geq1$. Since $0\leq g\leq1$ and $(\delta-d)/L_1=C$, $A$ is positive and continuous. Moreover,
\begin{align*}
 A'=-2w\quad\text{on }(0,1),\qquad AL_r=-W\quad\text{on }[1,\infty).
\end{align*}

\section{Two estimates for the radial functions}\label{inner}
It follows from \eqref{ode} that, for $0<r<1$,
\begin{equation}\label{gode}
 g''=\left(2a-\frac dr\right)g'-\left(\delta-\frac d{r^2}\right)g.
\end{equation}
In this section all derivatives at $r=1$ are taken from the left. Since $g(1)=1$ and $g'(1)=0$, \eqref{gode} gives $q'(1)=g''(1)=-k$. Recalling that $a'(1)=\beta\ell$, we obtain, as $r\uparrow1$,
\begin{align*}
 \frac{g'}g=k(1-r)+O((1-r)^2),\qquad
 \frac{\beta-a}a=\ell(1-r)+O((1-r)^2).
\end{align*}
This suggests comparing $g'/g$ with $K(\beta-a)/a$, where $K=k/\ell=\beta C$. We shall make this comparison for $2\tau\geq d$. For $2\tau<d$, we estimate $gg'$ directly.

We first record two identities valid for all $\beta>0$. Let $F=F_{n+2}$. By \eqref{F}, $\beta=\lambda/(n-F(\lambda))$ and $F(\mu)=1+\beta$. Hence
\begin{align*}
 F(\lambda)=n-\tau,\qquad F(\mu)-F(\lambda)=\ell.
\end{align*}
Evaluating $2xF'=x+F^2-nF$ and its derivative at $\lambda$, we obtain
\begin{align*}
 2\lambda F'(\lambda)=\lambda-\tau(n-\tau)=\tau(\ell-1),
\end{align*}
and
\begin{align*}
 2\lambda F''(\lambda)=1+(2F(\lambda)-n-2)F'(\lambda).
\end{align*}
Since $\lambda=\beta\tau$, it follows that
\begin{equation}\label{derivatives}
 2\beta F'(\lambda)=\ell-1,\qquad
 2\lambda F''(\lambda)=1+(d-1-2\tau)F'(\lambda).
\end{equation}

\begin{lemma}\label{parameters}
If $\tau\leq d/2$, then $k<2\ell$.
\end{lemma}
\begin{proof}
Let $D=d+2\ell$. It suffices to show that $\mu<\lambda+D$. Since $\mu$ lies below the first pole of $F$, we may assume that $\lambda+D$ also lies below this pole.
Put $X=F'(\lambda)$ and $m=d-2\tau\geq0$. Since $2\beta=D+m$, we have by \eqref{derivatives}
\begin{align*}
 0<X=\frac{\ell-1}{D+m}<\frac{\ell}{D},\qquad
 DX=\ell-1-mX.
\end{align*}
Since $s\mapsto s(d+\ell-s)$ is increasing on $[0,d/2]$, we obtain
\begin{align*}
 \lambda=\tau(d+\ell-\tau)\leq\frac{dD}{4},
 \qquad \frac{D^2}{4\lambda}\geq\frac Dd>1.
\end{align*}
By the expansion of $F$ in the proof of Lemma~\ref{radial}, $F''$ is positive and increasing below the first pole. Taylor's formula with integral remainder therefore gives
\begin{align*}
 F(\lambda+D)-F(\lambda)
 &\geq DX+\frac{D^2}{2}F''(\lambda)\\
 &=\ell-1+\frac{D^2}{4\lambda}(1-X)
   +mX\left(\frac{D^2}{4\lambda}-1\right)\\
 &>\ell-1+\frac{D}{d}\left(1-\frac{\ell}{D}\right)
 =\ell+\frac{\ell}{d}>\ell.
\end{align*}
Since $F(\mu)-F(\lambda)=\ell$ and $F$ is strictly increasing, we conclude that $\mu<\lambda+D$.
\end{proof}

\begin{proposition}\label{inprop}
For $0<r\leq1$ we have
\begin{equation}\label{in}
 (2a-\beta)w\leq Aa(\beta-a).
\end{equation}
\end{proposition}
\begin{proof}
The inequality is clear when $a\leq\beta/2$ or $r=1$. We write $\eta=\beta-a$ and distinguish two cases.

\smallskip
\noindent{\it Case 1. $\tau\geq d/2$.}
We first claim that
\begin{equation}\label{log}
 \frac{g'}g\leq K\left(\frac\beta a-1\right),\qquad 0<r<1.
\end{equation}
Set
\begin{align*}
 U=\frac\beta a-1,\qquad Z=\frac{\beta r}a,\qquad
 \theta=\frac{Z-r}{1-r},\qquad h=\frac{ra'}a.
\end{align*}
We extend $Z,\theta$ and $h$ to $[0,1]$ by continuity. Let $Y=g'/g$. By \eqref{gode},
\begin{align*}
 U'=-(1+U)\frac hr,\qquad
 Y'=(2a-d/r)Y-Y^2-\delta+d/r^2.
\end{align*}
Let $E=Y-KU$. Using $a(1+U)=\beta$, $h/r=\tau(1+U)+a-d/r$ and $\delta=d+K\ell$, we obtain
\begin{align*}
 &\frac1K\left[E'-\left(2a-\frac dr-Y-KU\right)E\right]\\
 =\quad &\left(2a-\frac dr\right)U-KU^2+(1+U)\frac hr
      -\ell+\frac dK(r^{-2}-1)\\
 =\quad &\frac{2hU}r-(\tau+K)U^2-d(r^{-1}-1)+\frac dK(r^{-2}-1).
\end{align*}
Substituting $rU=(1-r)\theta$ gives
\begin{equation}\label{E}
 E'=\left(2a-\frac dr-Y-KU\right)E+\frac{K(1-r)}{r^2}S(r),
\end{equation}
where
\begin{align*}
 S(r)=2h\theta-(\tau+K)(1-r)\theta^2-dr+\frac dK(1+r).
\end{align*}

We claim that $S$ is convex on $[0,1]$. By \eqref{F},
\begin{align*}
 Z=\frac{n-F_{n+2}(\lambda r^2)}{\tau}=\frac n\tau-\sum_{m\geq1}p_mr^{2m},\qquad p_m>0.
\end{align*}
Since $Z(1)=1$, we have $\sum_{m\geq1}p_m=n/\tau-1$. Thus
\begin{align*}
 \theta=1+\frac{Z-1}{1-r}
 =1+\sum_{m\geq1}p_m(1+r+\cdots+r^{2m-1}).
\end{align*}
Using also $Z'(1)=1-\ell$, we obtain
\begin{align*}
 \sum_{m\geq1}2mp_m=\ell-1,\qquad
 \theta=\sum_{j\geq0}\theta_jr^j,\quad
 \theta_0=\frac n\tau,\quad \theta_j=\sum_{2m>j}p_m\quad(j\geq1).
\end{align*}
Since both $-rZ'$ and $1/Z=F_n(\lambda r^2)/(\beta r^2)$ have nonnegative coefficients, so does $h=1-rZ'/Z$. All these series converge on a neighborhood of $[0,1]$ because the arguments of the Bessel quotients lie strictly below their first poles and the apparent singularity of $\theta$ at $1$ is removable.

It remains to estimate the coefficients of $(1-r)\theta^2$. Differentiating $Z=\beta r/a$ and using \eqref{ode}, we get $rZ'=nZ-\tau Z^2-\beta r^2$. Substitution of $Z=r+(1-r)\theta$ and division by $1-r$ give
\begin{align*}
 \tau(1-r)\theta^2=n\theta-2\tau r\theta+
 \frac{nr-(\beta+\tau)r^2-rZ'}{1-r}.
\end{align*}
For $j\geq2$ the coefficient of $r^j$ in the last fraction is
\begin{align*}
 n-\beta-\tau+\sum_{2m\leq j}2mp_m=-\sum_{2m>j}2mp_m.
\end{align*}
Thus the coefficient of $r^j$ in $\tau(1-r)\theta^2$ is
\begin{align*}
 n\theta_j-2\tau\theta_{j-1}-\sum_{2m>j}2mp_m
 \leq(n-2\tau-j-1)\theta_j\leq0.
\end{align*}
Here we used $\theta_{j-1}\geq\theta_j$, $2m\geq j+1$ in the sum and $2\tau\geq n-1$. Since $h\theta$ has nonnegative coefficients, all the coefficients of degree at least two in $S$ are nonnegative. This proves $S''\geq0$.

We next show that $S$ changes sign exactly once on $(0,1)$. Since $\theta(0)=n/\tau$, $\theta'(0)=n/\tau-1$, $h(0)=1$ and $h'(0)=0$, we have
\begin{align*}
 S'(0)-S(0)=d+\frac{2Kn}{\tau}>0.
\end{align*}
It follows from $S''\geq0$ that
\begin{align*}
 (1+r)S'(r)-S(r)=S'(0)-S(0)+\int_0^r(1+t)S''(t)\,dt>0.
\end{align*}
Thus $S(r)/(1+r)$ is strictly increasing.

On the other hand, multiplying \eqref{E} by
\begin{align*}
 I(r)=P(r)z(r)^2g(r)\exp\left(K\int_1^r U(t)\,dt\right),
\end{align*}
we obtain
\begin{align*}
 (IE)'=K I(r)\frac{1-r}{r^2}S(r).
\end{align*}
We have $E(1)=0$. Since $U\geq0$, the exponential factor is at most one. Using $a(r)=\lambda r/n+O(r^3)$ and $g(r)=g'(0)r+O(r^3)$ at zero, we get $E(r)=O(r^{-1})$ and $I(r)=O(r^{d+1})$. Thus $\lim_{r\downarrow0}I(r)E(r)=0$.

Extending $IE$ continuously by zero at $r=0$ and applying Rolle's theorem to $IE$ on $[0,1]$, we see that $S$ vanishes at some $r_*\in(0,1)$. The monotonicity of $S(r)/(1+r)$ implies that $S<0$ on $(0,r_*)$ and $S>0$ on $(r_*,1]$. Consequently $IE$ first decreases and then increases. Since $IE$ vanishes at both endpoints, we have $E\leq0$, proving \eqref{log}.

Since $Z'(1)=1-\ell$, we have $h(1)=\theta(1)=\ell$. In particular,
\begin{equation}\label{Send}
 S(1)=2\ell^2-d+\frac{2d}{K}>0.
\end{equation}
We shall use this inequality in the proof of Proposition~\ref{outprop}.

For $a>\beta/2$, it follows from \eqref{log} that
\begin{align*}
 (2a-\beta)w\leq Kg^2\eta\,\frac{2a-\beta}a\leq\frac K\beta g^2a\eta\leq Aa\eta,
\end{align*}
where we used $\beta(2a-\beta)\leq a^2$, $g^2\leq1$ and $A\geq C=K/\beta$.

\smallskip
\noindent{\it Case 2. $\tau<d/2$.}
By Lemma~\ref{parameters}, $K<2$. Since $2a-\beta\leq a$, the conclusion follows once we show $w\leq A\eta$ for $a\geq\beta/2$. Let $J=A\eta-w$. Set
\begin{align*}
 D=\delta-\frac d{r^2},\qquad
 B_0=a'+(2\beta-d/r)\eta=L-d\beta(1/r-1)+\eta^2.
\end{align*}
The last equality follows by inserting $a=\beta-\eta$ in \eqref{ode}. Differentiating $w=gg'$ and applying \eqref{gode}, we find
\begin{align*}
 w'=(g')^2+(2a-d/r)w-Dg^2.
\end{align*}
Since $J'=-2w\eta-Aa'-w'$ and $a+\eta=\beta$, the terms containing $w$ combine to give
\begin{align*}
 J'-(2\beta-d/r)J=-AB_0-(g')^2+Dg^2.
\end{align*}
On $[d/(2\beta),1]$, which is nonempty since $\beta=d+\ell-\tau>d/2$, both $a'$ and $2\beta-d/r$ are nonnegative, so $B_0\geq0$. Writing $t=1/r-1$, we get
\begin{align*}
 CB_0=k-dKt+C\eta^2\geq k-d(2t+t^2)=D.
\end{align*}
Since $A\geq C$, $B_0\geq0$ and $0\leq g\leq1$, we have $AB_0\geq\max\{D,0\}\geq Dg^2$. Consequently,
\begin{align*}
 (r^de^{-2\beta r}J)'\leq-r^de^{-2\beta r}(g')^2\leq0.
\end{align*}
Since $J(1)=0$, integration from $r$ to $1$ yields $J(r)\geq0$.

It remains to consider $2\beta r<d$ and $a\geq\beta/2$. Since $a(r)\leq\beta r$ by the power series for $a$, we have $r\geq1/2$. By $a'>0$,
\begin{align*}
 \lambda+a^2>\frac{da}r>2\beta a,\qquad
 \eta^2>\beta^2-\lambda=\beta(\beta-\tau)\geq\beta\ell=L.
\end{align*}
In the last inequality we used $\beta-\tau-\ell=d-2\tau\geq0$. By the concavity of $q$ and the fact that $q(1)=0$ and $q'(1)=-k$, we have
\begin{align*}
 q(r)\leq k(1-r),\qquad
 q(s)\geq q(r)\frac{1-s}{1-r}\quad (r\leq s\leq1).
\end{align*}
Using $g(s)\geq g(r)$ and $1/s\geq1$ in the integral below gives
\begin{align*}
 1-g(r)^2=2\int_r^1\frac{g(s)^2q(s)}s\,ds
 \geq g(r)^2q(r)(1-r)=r(1-r)w(r).
\end{align*}
On the other hand, $w=g^2q/r\leq k(1-r)/r$. Thus $C/w\geq r/[L(1-r)]$ since $C=k/L$. Adding the estimate for $(1-g^2)/w$ and applying the arithmetic-geometric mean inequality, we get
\begin{align*}
 \frac Aw\geq\frac r{L(1-r)}+r(1-r)\geq\frac{2r}{\sqrt L}\geq\frac1\eta.
\end{align*}
The last inequality follows from $2r\geq1$ and $\eta>\sqrt L$. This completes the proof.
\end{proof}

We next estimate $A'$ outside the unit ball.

\begin{proposition}\label{outprop}
Let
$\gamma=\begin{cases}
 2,&0<\beta\leq d,\\
 1,&\beta>d.
 \end{cases}$
Then for $r>1$,
\begin{equation}\label{out}
 A'(r)\geq-\frac{\gamma}{\beta} A(r)L_r.
\end{equation}
\end{proposition}
\begin{proof}
We first show that
\begin{equation}\label{endpoint}
 d(k-2\ell)\leq\gamma k\ell^2.
\end{equation}
If $\tau\leq d/2$, this follows from $k<2\ell$ by Lemma~\ref{parameters}. Suppose $\tau>d/2$. For $\beta\leq d$, multiplying \eqref{Send} by $k$ gives $d(k-2\ell)<2k\ell^2$, as desired.

For $\beta>d$ it suffices to show that $\ell^2\geq d$. If $d\geq4$, then $\ell=\tau+\beta-d>d/2\geq\sqrt d$. If $1\leq d\leq3$, we use \eqref{derivatives} and the strict convexity of $F_{n+2}$ to obtain
\begin{align*}
 \ell=1+2\beta F_{n+2}'(\lambda)>1+2\beta F_{n+2}'(0)
 =1+\frac{2\beta}{d+3}>1+\frac d3>\sqrt d.
\end{align*}
This proves \eqref{endpoint} in all cases.

For $r>1$, write $U=d+\ell-d/r$ and $J=\delta-d/r^2$. Then $U\geq\ell$, $J\geq k$, $L_r=\beta U$ and $A=J/(\beta U)$. Differentiating, we get
\begin{align*}
 A'=-\frac{d}{\beta r^2U^2}\left(J-\frac{2U}r\right).
\end{align*}
By \eqref{qseries}, $k=-q'(1)=\sum_{j\geq1}2jc_j\geq2$. It follows from \eqref{endpoint} that
\begin{align*}
 d\left(J-\frac{2U}r\right)
 =d(k-2\ell)+U^2-\ell^2\leq\gamma k\ell^2+U^2-\ell^2\leq\gamma kU^2.
\end{align*}
Thus $$A'\geq-\gamma k/(\beta r^2)\geq-\gamma J/\beta,$$ proving \eqref{out}.
\end{proof}

\section{Rearrangement of the first eigenfunction}\label{rearr}
Let $u$ be a positive first Robin eigenfunction on $\Omega$. By Arendt, ter Elst and Gl\"uck \cite[Theorem~4.5 and the discussion following it]{AG}, $u\in C(\ov\Omega)$ and $m=\min_{\ov\Omega}u>0$. Set $M=\max_{\ov\Omega}u$. Let $B_\rho$ be the ball of the same volume as $\Omega$ and let $f$ denote the radial profile of the Schwarz rearrangement of $u$ on $B_\rho$. For $m\leq t\leq M$, set
\begin{align*}
 \Omega_t&=\{x\in\Omega:u(x)>t\},& V(t)&=|\Omega_t|,\\
 \Gamma_t&=\{x\in\p\Omega:u(x)>t\},& E(t)&=\mathcal H^d(\Gamma_t).
\end{align*}
The function $E$ may have a jump at a level where the trace of $u$ is constant on a set of positive surface measure. However,
\begin{align*}
 T(t)=\int_{\p\Omega}(u-t)_+\ds=\int_t^M E(s)\,ds
\end{align*}
is Lipschitz continuous and $T'=-E$ almost everywhere.

Integrating the equation for $z$ over $B_r$, we have
\begin{align*}
 a(r)=\frac{\lambda\int_0^r z(s)P(s)\,ds}{P(r)z(r)}.
\end{align*}
For the superlevel set $\Omega_t$, the Robin boundary condition introduces the additional term $\beta\int_{\Gamma_t}u\ds=\beta T(t)+\beta t E(t)$. Accordingly, we define
\begin{align}\label{defc}
 c(r)=\frac{\lambda\int_0^r f(s)P(s)\,ds-\beta T(f(r))}{P(r)f(r)},\quad
 b(r)=\frac{E(f(r))}{P(r)},\quad p(r)=-\frac{f'(r)}{f(r)}.
\end{align}
Here $p$ is defined at points of differentiability of $f$. If $\Omega=B$ and $u=z$, then $b=0$ and $c=p=a$ on $(0,1)$.

\begin{lemma}\label{flux}
The functions $f$ and $c$ extend continuously to $[0,\rho]$ and are locally absolutely continuous on $(0,\rho)$. Moreover, $p>0$ almost everywhere and
\begin{align}\label{fluxeq}
 c'=\lambda-\frac dr c+p(c-\beta b),\qquad
 0\leq p(1-b)_+^2\leq c-\beta b
\end{align}
for almost every $r\in(0,\rho)$. At the endpoints we have
\begin{align*}
 c(0)=0,\qquad c(\rho)=\beta\frac{|\p\Omega|}{P(\rho)}.
\end{align*}
\end{lemma}
\begin{proof}
Since $\lambda>0$, $u$ is nonconstant. By analyticity in the connected domain $\Omega$, both the level sets and the critical set have zero volume. Indeed, at least one first derivative of $u$ is not identically zero. For $m\leq t_1<t_2\leq M$, applying the coarea formula on the complement of the critical set gives
\begin{align*}
 V(t_1)-V(t_2)=\int_{t_1}^{t_2}\int_{\{u=t\}\cap\Omega}
 \frac{1}{|\nabla u|}\,d\mathcal H^d\,dt.
\end{align*}
In particular, $V$ is absolutely continuous on $[m,M]$ and
\begin{align*}
 -V'(t)=\int_{\Sigma_t}\frac{1}{|\nabla u|}\,d\mathcal H^d,\qquad
 \Sigma_t=\{x\in\Omega:u(x)=t\},
\end{align*}
for almost every $t\in(m,M)$. Since $\Omega$ is connected and $u$ is continuous on $\ov\Omega$, each value in $(m,M)$ is attained in $\Omega$. By Sard's theorem, almost every intermediate level is regular and hence has positive surface measure. It follows that $-V'>0$ almost everywhere and $V$ decreases strictly from $|\Omega|$ to zero. The absolute continuity of $V$ and the fact that $V'\ne0$ almost everywhere imply that $V^{-1}$ is absolutely continuous. Indeed, if $N\subset(0,|\Omega|)$ is a null set, the change of variables formula gives
\begin{align*}
 \int_{V^{-1}(N)}|V'(t)|\,dt=|N|=0.
\end{align*}
Thus $V^{-1}$ maps null sets to null sets and, being continuous and monotone, is absolutely continuous.

By equimeasurability, $f(r)=V^{-1}(\omega_n r^n)$. Thus $f$ is locally absolutely continuous on $(0,\rho)$ and extends continuously to both endpoints with $f(0)=M$ and $f(\rho)=m$. Since $t\mapsto(V(t)/\omega_n)^{1/n}$ is locally absolutely continuous on $(m,M)$, sets of exceptional levels of measure zero correspond to sets of radii of measure zero. Hence, differentiating $V(f(r))=\omega_n r^n$, we obtain
\begin{align*}
 (-V'(f(r)))(-f'(r))=P(r)
\end{align*}
for almost every $r\in(0,\rho)$. In particular, $p>0$ almost everywhere. By \eqref{defc} and the Lipschitz continuity of $T$, $c$ is locally absolutely continuous. Using $T'=-E$, we obtain
\begin{align*}
 (Pfc)'=\lambda Pf+\beta E(f)f'.
\end{align*}
Dividing by $Pf$ and using $P'/P=d/r$ and $f'/f=-p$ yields the first identity in \eqref{fluxeq}.

To estimate $p$, we take $\varphi=(u-t)_+$ in \eqref{weak}. By the coarea formula,
\begin{align*}
 \int_t^M\int_{\Sigma_s}|\nabla u|\,d\mathcal H^d\,ds
 =\lambda\int_\Omega u(u-t)_+\,dx-\beta\int_{\p\Omega}u(u-t)_+\ds.
\end{align*}
Writing $(u-t)_+=\int_t^M\mathbf1_{\{u>s\}}\,ds$ in both integrals on the right and applying Fubini's theorem, we see that both sides are absolutely continuous in $t$. Differentiating for almost every $t$ and setting $t=f(r)$, we obtain
\begin{align*}
 I(t):=\int_{\Sigma_t}|\nabla u|\,d\mathcal H^d
 =\lambda\int_{\Omega_t}u\,dx-\beta\int_{\Gamma_t}u\ds=P(r)f(r)(c(r)-\beta b(r)).
\end{align*}
Here we used $\int_{\Omega_t}u\,dx=\int_0^r fP\,ds$ by equimeasurability, and $\int_{\Gamma_t}u\ds=T(t)+tE(t)$.

For almost every $t$, $\Omega_t$ has finite perimeter in $\Omega$ and $t$ is a regular value of $u$ in $\Omega$. Thus its relative perimeter is $\mathcal H^d(\Sigma_t)$. We extend $\mathbf1_{\Omega_t}$ by zero outside $\Omega$. By the Gauss--Green formula for functions of bounded variation on Lipschitz domains,
\begin{align*}
 \operatorname{Per}(\Omega_t;\R^n)=\mathcal H^d(\Sigma_t)
 +\int_{\p\Omega}\operatorname{Tr}_\Omega(\mathbf1_{\Omega_t})\ds
\end{align*}
(see \cite[Chapter~3]{AFP}). Indeed, the interior and boundary parts of the distributional derivative are mutually singular. By continuity of $u$, the interior trace is one where $u>t$ and zero where $u<t$. Since the sets $\p\Omega\cap\{u=t\}$ are pairwise disjoint and $|\p\Omega|<\infty$, at most countably many of them have positive surface measure. It follows that the boundary contribution equals $E(t)$ for almost every $t$. As $|\Omega_t|=|B_r|$ for $t=f(r)$, the isoperimetric inequality gives $P(r)\leq\mathcal H^d(\Sigma_t)+E(t)$. Applying Cauchy--Schwarz on $\Sigma_t$ to $|\nabla u|^{1/2}$ and $|\nabla u|^{-1/2}$ now gives
\begin{align*}
 (P(r)-E(t))_+^2\leq\mathcal H^d(\Sigma_t)^2\leq I(t)(-V'(t)).
\end{align*}
We take the positive part because $E(t)$ may exceed $P(r)$. Using the formula for $I(t)$ together with $-V'(t)=P(r)/(p(r)f(r))$ and canceling $P(r)^2$, we obtain $p(1-b)_+^2\leq c-\beta b$.

We now determine the endpoint values of $c$. The flux identity yields $c\geq\beta b\geq0$ almost everywhere, hence $c\geq0$ everywhere in $(0,\rho)$ by continuity. Since $T\geq0$ gives $c(r)\leq\lambda Mr/(nf(r))$, we have $c(0)=0$. Taking $1$ as a test function gives $\lambda\int_\Omega u\,dx=\beta\int_{\p\Omega}u\ds$. Since $f(\rho)=m>0$, we obtain
\begin{align*}
 P(\rho)m c(\rho)=\beta\int_{\p\Omega}u\ds-\beta\int_{\p\Omega}(u-m)\ds
 =\beta m|\p\Omega|.
\end{align*}
\end{proof}

For a $C^1$ function $H=H(r,s)$, set
\begin{align*}
 \mathcal D H=H_r+\left(\lambda-\frac dr s+s^2\right)H_s+
 \left(\frac dr-2s\right)H.
\end{align*}
By \eqref{ode}, for $0<r<1$ we have
\begin{align*}
 \frac{d}{dr}\big(Pz^2H(r,a(r))\big)=Pz^2\mathcal D H(r,a(r)).
\end{align*}
The following lemma gives a corresponding differential inequality for $f$ and $c$.

\begin{lemma}\label{comparison}
Let $I\subset(0,\rho)$ be an open interval on which $c<\beta$. Then
\begin{equation}\label{ric}
 c'\leq\lambda-\frac dr c+c^2\qquad\text{a.e. on }I.
\end{equation}
Suppose that $H$ is of class $C^1$ in a neighborhood of the graph of $c$ over $I$ and that, at $s=c(r)$,
\begin{equation}\label{cancel}
 H\geq0,\qquad s(\beta-s)H_s\leq(\beta-2s)H.
\end{equation}
Then for almost every $r\in I$,
\begin{align*}
 \frac{d}{dr}\big(Pf^2H(r,c(r))\big)\geq Pf^2\mathcal D H(r,c(r)).
\end{align*}
\end{lemma}
\begin{proof}
By Lemma~\ref{flux}, $p(r)>0$ and \eqref{fluxeq} holds for almost every $r\in I$. Fix such an $r$ and set $s=c(r)$. Then $0\leq b\leq s/\beta<1$ and
\begin{align*}
 0<p(1-b)^2\leq s-\beta b=s(1-b)-b(\beta-s).
\end{align*}
In particular, $0<s<\beta$. Multiplying by $s(1-b)+b(\beta-s)$ and dividing by $(1-b)^2$, we get
\begin{equation}\label{square}
 p(s-\beta b)\leq p\big[s(1-b)+b(\beta-s)\big]
 \leq s^2-\frac{b^2(\beta-s)^2}{(1-b)^2}\leq s^2.
\end{equation}
Together with \eqref{fluxeq}, this proves \eqref{ric}.

Let $\mathcal E=s^2-p(s-\beta b)\geq0$. Using $f'=-pf$ and \eqref{fluxeq}, we obtain
\begin{align*}
 \frac{(Pf^2H(r,c(r)))'}{Pf^2}-\mathcal D H(r,s)
 &=2(s-p)H-\mathcal E H_s\\
 &\geq\left(2(s-p)-\frac{\beta-2s}{s(\beta-s)}\mathcal E\right)H\\
 &=\frac{\beta H}{s(\beta-s)}
 \left\{s^2-p\big[s(1-b)+b(\beta-s)\big]\right\}\\
 &\geq0,
\end{align*}
where we used \eqref{cancel} in the first inequality and \eqref{square} in the last one.
\end{proof}

\begin{remark}
The proof of Theorem~\ref{main} also applies to a variable Robin parameter. Let $\alpha\in L^\infty(\p\Omega)$ satisfy $\alpha\geq\beta>0$ almost everywhere and denote by $\lambda_i^\alpha(\Omega)$ the eigenvalues corresponding to $\p_\nu u+\alpha(x)u=0$. Then
\begin{align*}
 \lambda_1^\alpha(\Omega)=\lambda_1^\beta(B_R)
 \quad\Longrightarrow\quad \lambda_2^\alpha(\Omega)\leq\lambda_2^\beta(B_R).
\end{align*}
Under the dilation $\Omega\mapsto R^{-1}\Omega$, the coefficient becomes $R\alpha(Rx)$ and its lower bound becomes $R\beta$. The boundary positivity theorem \cite[Theorem~4.5]{AG} also applies to this bounded real coefficient. In the normalized problem we replace $\beta T(t)$ in \eqref{defc} by $T_\alpha(t)$ and take
\begin{align*}
 T_\alpha(t)=\int_{\p\Omega}\alpha(u-t)_+\ds,\qquad
 b(r)=\frac{1}{\beta P(r)}\int_{\Gamma_{f(r)}}\alpha\ds.
\end{align*}
Since $T_\alpha'(t)=-\int_{\Gamma_t}\alpha\ds$ almost everywhere, the identity in \eqref{fluxeq} is unchanged. The coarea and perimeter estimates now yield
\begin{align*}
 p(1-b)_+^2\leq p\left(1-\frac{E(f(r))}{P(r)}\right)_+^2
 \leq c-\beta b,
\end{align*}
where the first inequality uses $\alpha\geq\beta$. Moreover,
\begin{align*}
 c(\rho)=\frac{1}{P(\rho)}\int_{\p\Omega}\alpha\ds
 \geq\beta\frac{|\p\Omega|}{P(\rho)}\geq\beta.
\end{align*}
The proof below applies since the boundary terms involving $\alpha$ cancel in Step~1. If $c(\rho)>\beta$, then Steps~2 and~4 give strict inequality. Thus equality holds precisely when $\Omega$ is a ball and $\alpha=\beta$ almost everywhere on $\p\Omega$.
\end{remark}

\section{Proof of Theorem~\ref{main}}\label{proofmain}

\begin{proof}
By \eqref{scale}, it suffices to prove the theorem for $R=1$. As in Sections~\ref{ball} and~\ref{rearr}, we write
\begin{align*}
 \lambda_1^\beta(\Omega)=\lambda_1^\beta(B)=\lambda,\qquad
 \lambda_2^\beta(B)=\mu,\qquad |B_\rho|=|\Omega|.
\end{align*}
Let $u>0$ be a first eigenfunction on $\Omega$ and let $f$ be the radial profile of its Schwarz rearrangement. We divide the proof into four steps.

\smallskip
\noindent{\it Step 1. Reduction to an integral inequality.}
Following Ashbaugh and Benguria \cite{AB}, we choose $y\in\R^n$ such that, with $r=|x-y|$,
\begin{align*}
 \phi_i(x)=g(r)\frac{x_i-y_i}{r},\qquad
 \int_\Omega \phi_i u^2\,dx=0,\quad 1\leq i\leq n.
\end{align*}
To see that such a point exists, let $G(t)=\int_0^t g(s)\,ds$ and minimize
\begin{align*}
 \mathcal F(y)=\int_\Omega G(|x-y|)u(x)^2\,dx.
\end{align*}
Since $g=1$ on $[1,\infty)$ and $\Omega$ is bounded, $\mathcal F(y)$ tends to infinity as $|y|\to\infty$. Moreover, $g(0)=0$ and $|g|\leq1$, so differentiation under the integral sign gives $\p_{y_i}\mathcal F=-\int_\Omega \phi_i u^2\,dx$. Hence any minimum point of $\mathcal F$ satisfies the required orthogonality conditions.

Since $g'$ and $g(r)/r$ are bounded, each $\phi_i$ is Lipschitz continuous upon setting $\phi_i(y)=0$. Thus $u\phi_i,u\phi_i^2\in H^1(\Omega)$. Using $u\phi_i$ as a test function for $\lambda_2^\beta(\Omega)$, we obtain
\begin{align*}
 \lambda_2^\beta(\Omega)\int_\Omega u^2\phi_i^2\,dx
 &\leq\int_\Omega|\nabla(u\phi_i)|^2\,dx+\beta\int_{\p\Omega}u^2\phi_i^2\ds\\
 &=\lambda\int_\Omega u^2\phi_i^2\,dx+\int_\Omega u^2|\nabla \phi_i|^2\,dx.
\end{align*}
Here the equality follows from \eqref{weak} with $\varphi=u\phi_i^2$ and the identity
\begin{align*}
 |\nabla(u\phi_i)|^2=\langle\nabla u,\nabla(u\phi_i^2)\rangle+u^2|\nabla \phi_i|^2.
\end{align*}
For $x\ne y$, write $\xi=(x-y)/r$. The radial and tangential components in
\begin{align*}
 \nabla \phi_i=g'\xi_i\xi+\frac gr(e_i-\xi_i\xi)
\end{align*}
are orthogonal, where $e_i$ is the $i$th coordinate vector. Since $\sum_i|e_i-\xi_i\xi|^2=n-1$, we have
\begin{align*}
 \sum_{i=1}^n \phi_i^2=g^2,\qquad
 \sum_{i=1}^n|\nabla \phi_i|^2=(g')^2+\frac d{r^2}g^2,
\end{align*}
where $d=n-1$. Summing the variational inequalities over $i$ and recalling that $\delta=\mu-\lambda$, we obtain
\begin{align*}
 (\lambda_2^\beta(\Omega)-\mu)\int_\Omega u^2g^2\,dx
 \leq\int_\Omega W(|x-y|)u^2\,dx.
\end{align*}
By Lemma~\ref{radial}, $W+\delta$ is nonnegative and decreasing. Extend $u$ by zero to a ball centered at $y$ containing $\Omega$. Applying the Hardy--Littlewood inequality on this ball to $W(|x-y|)+\delta$ and $u^2$, and canceling the terms involving $\delta$ by equimeasurability, we obtain
\begin{equation}\label{reduce}
 (\lambda_2^\beta(\Omega)-\mu)\int_\Omega g(|x-y|)^2u^2\,dx
 \leq\int_0^\rho W(r)f(r)^2P(r)\,dr.
\end{equation}
Since $\int_\Omega g(|x-y|)^2u^2\,dx>0$, it suffices, in view of \eqref{ballid}, to prove that
\begin{equation}\label{weight}
 \int_0^\rho W(r)f(r)^2P(r)\,dr\leq
 \int_0^1 W(r)z(r)^2P(r)\,dr=0,
\end{equation}
with strict inequality unless $\Omega$ is a ball.

\smallskip
\noindent{\it Step 2. Comparison of $c$ with $a$.}
The endpoint values in Lemma~\ref{flux} and the isoperimetric inequality give
\begin{align*}
 c(0)=0,\qquad c(\rho)=\beta\frac{|\p\Omega|}{P(\rho)}\geq\beta.
\end{align*}
Since $c$ is continuous, we may set
\begin{align*}
 r_0=\min\{r\in[0,\rho]:c(r)=\beta\}.
\end{align*}
Equality in the isoperimetric inequality implies that $\Omega$ agrees with a ball up to a null set. Since both domains are Lipschitz, the complement of each has positive lower density at every boundary point. Hence the domains coincide. If $\Omega$ is not a ball, then $c(\rho)>\beta$ and $r_0<\rho$. We claim that
\begin{equation}\label{first}
 1\leq r_0\leq\rho,\qquad 0\leq c(r)\leq a(r)\quad(0\leq r\leq1).
\end{equation}
Indeed, since $c<\beta$ on $(0,r_0)$, Lemma~\ref{comparison} gives \eqref{ric} on this interval. Subtracting the equation for $a$ in \eqref{ode} and multiplying by $r^d$ gives
\begin{align*}
 (r^d(c-a))'\leq(a+c)r^d(c-a)
 \quad\text{a.e. on }(0,\min\{r_0,1\}).
\end{align*}
Multiplying by $\exp(-\int_0^r(a+c)\,ds)$ and integrating from $\varepsilon$ to $r$, we obtain $c\leq a$ upon letting $\varepsilon\downarrow0$, since $r^d(c-a)\to0$ at zero. If $r_0<1$, continuity would give $\beta=c(r_0)\leq a(r_0)<\beta$. Thus $r_0\geq1$, and the comparison holds on the entire interval $[0,1]$.

Since $W<0$ for $r\geq1$, it remains to estimate the integral over $[0,r_0]$. For this purpose we construct a function $\mathcal P$ satisfying
\begin{equation}\label{target}
 \mathcal P'(r)\geq P(r)f(r)^2W(r)\quad\text{a.e. on }(0,r_0),
 \qquad \mathcal P(0)=\mathcal P(r_0)=0.
\end{equation}
On the unit ball, \eqref{ballid} gives equality in \eqref{target} with $\mathcal P=Pz^2w$. For a general domain, we have
\begin{align*}
 (Pf^2w)'=Pf^2\big[W+2(a-p)w\big]\qquad\text{a.e. on }(0,1).
\end{align*}
The estimate $c\leq a$ does not determine the sign of $a-p$. To apply Lemma~\ref{comparison}, we look for a function of the form
\begin{align*}
 \mathcal P(r)=P(r)f(r)^2H(r,c(r)).
\end{align*}
We require that $H$ satisfy \eqref{cancel} and $\mathcal DH\geq W$ and that $\mathcal P$ vanish at both endpoints.

\smallskip
\noindent{\it Step 3. Construction of the comparison function.}
We extend $a$ by $\beta$ for $r>1$ and put $L_r=0$ for $0<r<1$. Recall that $g=1$ and $w=0$ for $r\geq1$. In view of \eqref{ode}, \eqref{ballid} and the definition of $A$, we have, for $0<r<1$ or $r>1$,
\begin{equation}\label{extension}
 a'=\lambda-\frac dr a+a^2-L_r,\qquad
 w'+\left(\frac dr-2a\right)w=W+AL_r.
\end{equation}
Indeed, for $r>1$ both sides of each identity vanish.

Let $e=a-s$, where $0\leq s\leq a$. To compute $\mathcal DH$, we differentiate $H(r,s(r))$ along a solution of $s'=\lambda-(d/r)s+s^2$ and add $(d/r-2s)H$. It follows from \eqref{extension} that
\begin{align*}
 e'=\left(a+s-\frac dr\right)e-L_r.
\end{align*}
We first consider the linear expression $w+Ae$. Using \eqref{extension} again, we obtain
\begin{align*}
 \mathcal D(w+Ae)-W
 &=AL_r+2ew+A'e+Ae'+\left(\frac dr-2s\right)Ae\\
 &=(A'+2w)e+Ae^2.
\end{align*}
For $r<1$, we have $A'+2w=0$. For $r>1$, $w=0$ and Proposition~\ref{outprop} gives $A'e\geq-\gamma AL_re/\beta$. To compensate for this term, we compute
\begin{align*}
 \mathcal D(Ae^2)
 &=A'e^2+2Aee'+\left(\frac dr-2s\right)Ae^2\\
 &=\left[A'+\left(2a-\frac dr\right)A\right]e^2-2AL_re.
\end{align*}
This suggests taking
\begin{align*}
 \Phi(e)=e-\frac{\gamma e^2}{2\beta},\qquad H(r,s)=w(r)+A(r)\Phi(a(r)-s),
\end{align*}
where $\gamma$ is given in Proposition~\ref{outprop}. Since $0\leq e\leq a\leq\beta$ and $\gamma\leq2$, both $\Phi(e)$ and $H$ are nonnegative. Combining the preceding identities, we get
\begin{align*}
 \mathcal DH-W
 &=(A'+2w)e+Ae^2-\frac{\gamma e^2}{2\beta}
 \left[A'+\left(2a-\frac dr\right)A\right]+\frac{\gamma AL_r}{\beta}e\\
 &=\left(A'+2w+\frac{\gamma AL_r}{\beta}\right)\Phi(e)+\frac{e^2}{2\beta}
 \left[2\gamma w+A\left(2\beta-2\gamma a+\frac{\gamma d}r+
 \frac{\gamma^2 L_r}{\beta}\right)\right].
\end{align*}
The coefficient of $\Phi(e)$ is zero for $r<1$ and nonnegative for $r>1$ by \eqref{out}. If $\gamma=1$, the last term is nonnegative since $a\leq\beta$. If $\gamma=2$, then $\beta\leq d$. For $0<r<1$ we have
\begin{align*}
 \beta-2a+\frac dr+\frac{2L_r}{\beta}\geq\frac dr-\beta\geq0,
\end{align*}
while for $r>1$ the expression on the left is equal to $\tau+L_r/\beta>0$.
Hence $\mathcal DH\geq W$ in both cases.

\smallskip
\noindent{\it Step 4. Proof of \eqref{weight} and the equality case.}
When $\gamma=2$, $\Phi'$ changes sign on $[0,\beta]$. We verify the second inequality in \eqref{cancel} directly. For fixed $r>0$, set
\begin{align*}
 D(s)=(\beta-2s)H(r,s)-s(\beta-s)H_s(r,s).
\end{align*}
Writing $H(r,s)=h_0+h_1s+h_2s^2$, we obtain
\begin{align*}
 D(s)=(\beta-2s)h_0-(h_1+\beta h_2)s^2.
\end{align*}
In particular,
\begin{align*}
 \left(\frac{D(s)}{s^2}\right)'=-\frac{2(\beta-s)}{s^3}H(r,0)\leq0,
 \qquad 0<s\leq a.
\end{align*}
Thus $D(s)/s^2\geq D(a)/a^2$ for $0<s\leq a$. Since $\Phi(0)=0$ and $\Phi'(0)=1$,
\begin{align*}
 D(a)=Aa(\beta-a)-(2a-\beta)w.
\end{align*}
For $r\leq1$, this is nonnegative by \eqref{in} in Proposition~\ref{inprop}. For $r>1$, it vanishes since $a=\beta$ and $w=0$. It follows by continuity that $D(s)\geq0$ on $[0,a]$.

By \eqref{first} and the definition of $r_0$, we have $0\leq c(r)\leq a(r)$ on $(0,r_0)$. Since $H$ is $C^1$ on each side of $r=1$, we can apply Lemma~\ref{comparison} on $(0,1)$ and, if $r_0>1$, on $(1,r_0)$. Together with Step~3 this gives, for almost every $r\in(0,r_0)$,
\begin{align*}
 \mathcal P'(r)=\frac{d}{dr}\big(Pf^2H(r,c(r))\big)
 \geq Pf^2\mathcal DH(r,c(r))\geq Pf^2W.
\end{align*}
The functions $a$, $A$ and $w$ are continuous and piecewise $C^1$ with bounded one-sided derivatives at $1$. Thus $\mathcal P$ is locally absolutely continuous on $(0,r_0)$ even when $r_0>1$. Since $P(0)=0$ and $f,H$ remain bounded near zero, $\mathcal P(r)\to0$ as $r\downarrow0$. At the other endpoint, $c(r_0)=\beta$ and $r_0\geq1$ give $H(r_0,c(r_0))=A(r_0)\Phi(0)=0$. This proves \eqref{target}, including the case $r_0=1$.

Integrating \eqref{target} on compact subintervals of $(0,r_0)$ and passing to the endpoints, we get
\begin{align*}
 \int_0^{r_0}Wf^2P\,dr\leq\mathcal P(r_0)-\mathcal P(0)=0.
\end{align*}
Since $W(r)\leq W(1)=-k$ for $r\geq r_0$, it follows that
\begin{align*}
 \int_0^\rho Wf^2P\,dr\leq -k\int_{r_0}^\rho f^2P\,dr\leq0.
\end{align*}
If $\Omega$ is not a ball, then $c(\rho)>\beta$ and hence $r_0<\rho$ by Step~2. Since $k>0$ and $\int_{r_0}^\rho f^2P\,dr>0$, the inequality in \eqref{weight} is strict and $\lambda_2^\beta(\Omega)<\mu$ by \eqref{reduce}. If $\Omega$ is a ball, the equality of the first eigenvalues forces its radius to be one, so equality follows by translation invariance.

Finally, we return to the original domain and Robin parameter. By \eqref{scale},
\begin{align*}
 R^2\lambda_2^\beta(\Omega)=\lambda_2^{\beta R}(R^{-1}\Omega)
 \leq\lambda_2^{\beta R}(B_1)=R^2\lambda_2^\beta(B_R).
\end{align*}
Dividing by $R^2$ proves \eqref{ppw}, with equality if and only if $\Omega$ is a translate of $B_R$.
\end{proof}

\section*{AI disclosure.}
 The authors used OpenAI's ChatGPT as an assistive tool in the development of the paper. The authors take full responsibility for all mathematical arguments.

\bibliographystyle{alpha}
\bibliography{ref}

@book {AFP,
    AUTHOR = {Ambrosio, Luigi and Fusco, Nicola and Pallara, Diego},
     TITLE = {Functions of bounded variation and free discontinuity
              problems},
    SERIES = {Oxford Mathematical Monographs},
 PUBLISHER = {The Clarendon Press, Oxford University Press, New York},
      YEAR = {2000},
     PAGES = {xviii+434},
      ISBN = {0-19-850245-1},
   MRCLASS = {49-02 (49J45 49K10 49Qxx)},
  MRNUMBER = {1857292},
MRREVIEWER = {J.\ E.\ Brothers},
}

@article {AG,
    AUTHOR = {Arendt, Wolfgang and ter Elst, A. F. M. and Gl\"{u}ck, Jochen},
     TITLE = {Strict positivity for the principal eigenfunction of elliptic
              operators with various boundary conditions},
   JOURNAL = {Adv. Nonlinear Stud.},
  FJOURNAL = {Advanced Nonlinear Studies},
    VOLUME = {20},
      YEAR = {2020},
    NUMBER = {3},
     PAGES = {633--650},
      ISSN = {1536-1365,2169-0375},
   MRCLASS = {35P15 (35B50 35J15 35K08)},
  MRNUMBER = {4129345},
MRREVIEWER = {Rodica\ Luca},
       DOI = {10.1515/ans-2020-2091},
       URL = {https://doi.org/10.1515/ans-2020-2091},
}

@article {AB92,
    AUTHOR = {Ashbaugh, Mark S. and Benguria, Rafael D.},
     TITLE = {A sharp bound for the ratio of the first two eigenvalues of
              {D}irichlet {L}aplacians and extensions},
   JOURNAL = {Ann. of Math. (2)},
  FJOURNAL = {Annals of Mathematics. Second Series},
    VOLUME = {135},
      YEAR = {1992},
    NUMBER = {3},
     PAGES = {601--628},
      ISSN = {0003-486X,1939-8980},
   MRCLASS = {35P15 (35J05)},
  MRNUMBER = {1166646},
MRREVIEWER = {Cornelius\ O.\ Horgan},
       DOI = {10.2307/2946578},
       URL = {https://doi.org/10.2307/2946578},
}

@article {AB,
    AUTHOR = {Ashbaugh, Mark S. and Benguria, Rafael D.},
     TITLE = {A second proof of the {P}ayne-{P}\'{o}lya-{W}einberger
              conjecture},
   JOURNAL = {Comm. Math. Phys.},
  FJOURNAL = {Communications in Mathematical Physics},
    VOLUME = {147},
      YEAR = {1992},
    NUMBER = {1},
     PAGES = {181--190},
      ISSN = {0010-3616,1432-0916},
   MRCLASS = {33C10},
  MRNUMBER = {1171765},
MRREVIEWER = {Boro\ D\"{o}ring},
       URL = {http://projecteuclid.org/euclid.cmp/1104250531},
}

@article {ABS,
    AUTHOR = {Ashbaugh, Mark S. and Benguria, Rafael D.},
     TITLE = {A sharp bound for the ratio of the first two {D}irichlet
              eigenvalues of a domain in a hemisphere of {$S^n$}},
   JOURNAL = {Trans. Amer. Math. Soc.},
  FJOURNAL = {Transactions of the American Mathematical Society},
    VOLUME = {353},
      YEAR = {2001},
    NUMBER = {3},
     PAGES = {1055--1087},
      ISSN = {0002-9947,1088-6850},
   MRCLASS = {35P15 (35J25 58J50)},
  MRNUMBER = {1707696},
MRREVIEWER = {Jan\ Bochenek},
       DOI = {10.1090/S0002-9947-00-02605-2},
       URL = {https://doi.org/10.1090/S0002-9947-00-02605-2},
}

@article {BLH,
    AUTHOR = {Benguria, Rafael D. and Linde, Helmut},
     TITLE = {A second eigenvalue bound for the {D}irichlet {L}aplacian in
              hyperbolic space},
   JOURNAL = {Duke Math. J.},
  FJOURNAL = {Duke Mathematical Journal},
    VOLUME = {140},
      YEAR = {2007},
    NUMBER = {2},
     PAGES = {245--279},
      ISSN = {0012-7094,1547-7398},
   MRCLASS = {58J50 (35P15 49R50)},
  MRNUMBER = {2359820},
MRREVIEWER = {B.\ Hellwig},
       DOI = {10.1215/S0012-7094-07-14022-5},
       URL = {https://doi.org/10.1215/S0012-7094-07-14022-5},
}

@article {Bossel,
    AUTHOR = {Bossel, Marie-H\'{e}l\`ene},
     TITLE = {Membranes \'{e}lastiquement li\'{e}es: extension du
              th\'{e}or\`eme de {R}ayleigh-{F}aber-{K}rahn et de
              l'in\'{e}galit\'{e} de {C}heeger},
   JOURNAL = {C. R. Acad. Sci. Paris S\'{e}r. I Math.},
  FJOURNAL = {Comptes Rendus des S\'{e}ances de l'Acad\'{e}mie des Sciences.
              S\'{e}rie I. Math\'{e}matique},
    VOLUME = {302},
      YEAR = {1986},
    NUMBER = {1},
     PAGES = {47--50},
      ISSN = {0249-6291},
   MRCLASS = {35P15 (35J05 49H05 58G25)},
  MRNUMBER = {827106},
MRREVIEWER = {Catherine\ Bandle},
}

@article {CWZ,
    AUTHOR = {Chen, Daguang and Wang, Kui and Zhu, Anqiang},
     TITLE = {Faber {K}rahn inequality of {R}obin eigenvalue of the
weighted {L}aplacian},
   JOURNAL = {arXiv:2607.06947},
  FJOURNAL = {arXiv:2607.06947},
    VOLUME = {},
      YEAR = {2026},
    NUMBER = {},
     PAGES = {},
}

@article {GWZ2,
    AUTHOR = {Gao, Yi and Wang, Kui and Zhu, Anqiang},
     TITLE = {A {P}ayne--{P}\'olya--{W}einberger inequality for {R}obin eigenvalues on convex planar domains},
   JOURNAL = { Preprint},
  FJOURNAL = {Preprint},
    VOLUME = {},
      YEAR = {2026},
    NUMBER = {},
     PAGES = {},
}

@article {DS,
    AUTHOR = {Dai, Guowei and Sun, Yingxin},
     TITLE = {Upper bounds for the ratio of the first two eigenvalues of the {R}obin {L}aplacian},
   JOURNAL = {arXiv:2511.20988v4},
  FJOURNAL = {arXiv:2511.20988v4},
    VOLUME = {},
      YEAR = {2025},
    NUMBER = {},
     PAGES = {},
}

@article {DShi,
    AUTHOR = {Dai, Qiuyi and Shi, Feilin},
     TITLE = {PPW and Chitti type inequalities for the {R}obin {L}aplacian operator},
   JOURNAL = {arXiv:1402.2338},
  FJOURNAL = {arXiv:1402.2338},
    VOLUME = {},
      YEAR = {2014},
    NUMBER = {},
     PAGES = {},
}

@article {Daners,
    AUTHOR = {Daners, Daniel},
     TITLE = {A {F}aber-{K}rahn inequality for {R}obin problems in any space
              dimension},
   JOURNAL = {Math. Ann.},
  FJOURNAL = {Mathematische Annalen},
    VOLUME = {335},
      YEAR = {2006},
    NUMBER = {4},
     PAGES = {767--785},
      ISSN = {0025-5831,1432-1807},
   MRCLASS = {35P15 (35J25)},
  MRNUMBER = {2232016},
MRREVIEWER = {Siegfried\ Carl},
       DOI = {10.1007/s00208-006-0753-8},
       URL = {https://doi.org/10.1007/s00208-006-0753-8},
}

@article {FL,
    AUTHOR = {Freitas, Pedro and Laugesen, Richard S.},
     TITLE = {From {N}eumann to {S}teklov and beyond, via {R}obin: the
              {W}einberger way},
   JOURNAL = {Amer. J. Math.},
  FJOURNAL = {American Journal of Mathematics},
    VOLUME = {143},
      YEAR = {2021},
    NUMBER = {3},
     PAGES = {969--994},
      ISSN = {0002-9327,1080-6377},
   MRCLASS = {31B25 (35J05)},
  MRNUMBER = {4270262},
       DOI = {10.1353/ajm.2021.0024},
       URL = {https://doi.org/10.1353/ajm.2021.0024},
}

@article {GWZ,
    AUTHOR = {Gao, Yi and Wang, Kui and Zhu, Anqiang},
     TITLE = {An isoperimetric inequality for the second {R}obin eigenvalue
              of the weighted {L}aplacian},
   JOURNAL = {J. Funct. Anal.},
  FJOURNAL = {Journal of Functional Analysis},
    VOLUME = {292},
      YEAR = {2027},
    NUMBER = {4},
     PAGES = {Paper No. 111740},
      ISSN = {0022-1236,1096-0783},
   MRCLASS = {35P15 (58C40 58E30)},
  MRNUMBER = {5153424},
       DOI = {10.1016/j.jfa.2026.111740},
       URL = {https://doi.org/10.1016/j.jfa.2026.111740},
}

@article {L19,
    AUTHOR = {Laugesen, Richard S.},
     TITLE = {The {R}obin {L}aplacian---{S}pectral conjectures, rectangular
              theorems},
   JOURNAL = {J. Math. Phys.},
  FJOURNAL = {Journal of Mathematical Physics},
    VOLUME = {60},
      YEAR = {2019},
    NUMBER = {12},
     PAGES = {121507, 31},
      ISSN = {0022-2488,1089-7658},
   MRCLASS = {35P15 (35J05 35J20)},
  MRNUMBER = {4041440},
       DOI = {10.1063/1.5116253},
       URL = {https://doi.org/10.1063/1.5116253},
}

@article {LW,
    AUTHOR = {Li, Xiaolong and Wang, Kui},
     TITLE = {First {R}obin eigenvalue of the {$p$}-{L}aplacian on
              {R}iemannian manifolds},
   JOURNAL = {Math. Z.},
  FJOURNAL = {Mathematische Zeitschrift},
    VOLUME = {298},
      YEAR = {2021},
    NUMBER = {3-4},
     PAGES = {1033--1047},
      ISSN = {0025-5874,1432-1823},
   MRCLASS = {58C40 (35P15 35P30 58J50)},
  MRNUMBER = {4282119},
MRREVIEWER = {Dumitru\ Motreanu},
       DOI = {10.1007/s00209-020-02645-y},
       URL = {https://doi.org/10.1007/s00209-020-02645-y},
}

@article {LWH,
    AUTHOR = {Li, Xiaolong and Wang, Kui},
     TITLE = {Robin heat kernel comparison on manifolds},
   JOURNAL = {Calc. Var. Partial Differential Equations},
  FJOURNAL = {Calculus of Variations and Partial Differential Equations},
    VOLUME = {65},
      YEAR = {2026},
    NUMBER = {9},
     PAGES = {Paper No. 257, 24},
      ISSN = {0944-2669,1432-0835},
   MRCLASS = {35K08 (35P15 58J35)},
  MRNUMBER = {5123243},
       DOI = {10.1007/s00526-026-03420-3},
       URL = {https://doi.org/10.1007/s00526-026-03420-3},
}

@article {LWW,
    AUTHOR = {Li, Xiaolong and Wang, Kui and Wu, Haotian},
     TITLE = {On the second {R}obin eigenvalue of the {L}aplacian},
   JOURNAL = {Calc. Var. Partial Differential Equations},
  FJOURNAL = {Calculus of Variations and Partial Differential Equations},
    VOLUME = {62},
      YEAR = {2023},
    NUMBER = {9},
     PAGES = {Paper No. 256, 17},
      ISSN = {0944-2669,1432-0835},
   MRCLASS = {58C40 (35P15 49Q10 49R05 58J50)},
  MRNUMBER = {4659884},
MRREVIEWER = {Richard\ S.\ Laugesen},
       DOI = {10.1007/s00526-023-02607-2},
       URL = {https://doi.org/10.1007/s00526-023-02607-2},
}

@article {PPW,
    AUTHOR = {Payne, L. E. and P\'{o}lya, G. and Weinberger, H. F.},
     TITLE = {On the ratio of consecutive eigenvalues},
   JOURNAL = {J. Math. and Phys.},
  FJOURNAL = {Journal of Mathematics and Physics},
    VOLUME = {35},
      YEAR = {1956},
     PAGES = {289--298},
      ISSN = {0097-1421},
   MRCLASS = {35.0X},
  MRNUMBER = {84696},
MRREVIEWER = {E.\ C.\ Titchmarsh},
       DOI = {10.1002/sapm1956351289},
       URL = {https://doi.org/10.1002/sapm1956351289},
}

@article {PS01,
    AUTHOR = {Payne, L. E. and Schaefer, P. W.},
     TITLE = {Eigenvalue and eigenfunction inequalities for the elastically
              supported membrane},
   JOURNAL = {Z. Angew. Math. Phys.},
  FJOURNAL = {Zeitschrift f\"{u}r Angewandte Mathematik und Physik. ZAMP.
              Journal of Applied Mathematics and Physics. Journal de
              Math\'{e}matiques et de Physique Appliqu\'{e}es},
    VOLUME = {52},
      YEAR = {2001},
    NUMBER = {5},
     PAGES = {888--895},
      ISSN = {0044-2275,1420-9039},
   MRCLASS = {35P15 (35B50 35J25 74G99 74K15)},
  MRNUMBER = {1872006},
MRREVIEWER = {Catherine\ Bandle},
       DOI = {10.1007/PL00001580},
       URL = {https://doi.org/10.1007/PL00001580},
}

@book {Watson,
    AUTHOR = {Watson, G. N.},
     TITLE = {A treatise on the theory of {B}essel functions},
    SERIES = {Cambridge Mathematical Library},
      NOTE = {Reprint of the second (1944) edition},
 PUBLISHER = {Cambridge University Press, Cambridge},
      YEAR = {1995},
     PAGES = {viii+804},
      ISBN = {0-521-48391-3},
   MRCLASS = {33C10 (01A75 33-01 33-02)},
  MRNUMBER = {1349110},
MRREVIEWER = {R.\ A.\ Askey},
}
\end{document}